\documentclass[11pt,reqno]{amsart}
\usepackage[T1]{fontenc}
\ifdefined\pdftexversion
  \usepackage[utf8]{inputenc}
\fi
\usepackage{lmodern,amsmath,amssymb,amsthm}
\usepackage[expansion=false]{microtype}
\usepackage[margin=30mm,headheight=14pt]{geometry}
\usepackage{xcolor}
\colorlet{ink}{blue!80!black}
\usepackage[unicode=true,colorlinks=true,linkcolor=ink,citecolor=ink,urlcolor=ink]{hyperref}
\hypersetup{pdftitle={A renorming of c\unichar{8320} with the fixed point property},pdfauthor={Cleon S. Barroso}}
\newtheorem{theorem}{Theorem}[section]
\newtheorem{lemma}[theorem]{Lemma}
\newtheorem{corollary}[theorem]{Corollary}
\newtheorem{proposition}[theorem]{Proposition}
\newtheorem*{problem}{Problem}
\numberwithin{equation}{section}
\newcommand{\NN}{\mathbb N}
\newcommand{\RR}{\mathbb R}
\newcommand{\ep}{\varepsilon}
\newcommand{\sn}[1]{\lVert#1\rVert_\infty}
\newcommand{\ball}{B_{\ell_1}}
\newcommand{\doi}[1]{\href{https://doi.org/#1}{doi:\nolinkurl{#1}}}
\newcommand{\clim}{\operatorname{clim}}
\newcommand{\U}{\mathcal U}
\newcommand{\dist}{\operatorname{dist}}
\newcommand{\diam}{\operatorname{diam}}

\newcommand{\Fix}{\operatorname{Fix}}
\title[A renorming of \(c_0\) with the fixed point property]{A renorming of \(c_0\) with the fixed point property}
\author{Cleon S. Barroso}
\address{Department of Mathematics, Federal University of Cear\'a, Brazil}
\email{cleonbar@mat.ufc.br}
\date{\today}
\begin{document}
\begin{abstract}
For each \(\eta>0\) we construct a norm \(N\) on real \(c_0\) satisfying
\(\|x\|_\infty\le N(x)\le(1+\eta)\|x\|_\infty\)
for which every nonexpansive self-map of a nonempty bounded closed
convex subset of \(c_0\) has a fixed point. The same formula defines a
norm on \(\ell_\infty\) with normal structure. We extend the map to the
coordinatewise closure of its domain in \(\ell_\infty\) by approximating
averages of truncations by points of the domain. Normal structure and
coordinatewise lower semicontinuity of the norm give a fixed point of
the extension. Two comparisons of tails and a subdivision argument
show that a fixed point outside \(c_0\) forces the original map to be
the identity. For every such map other than the identity, each convex
subset of its fixed point set is relatively weakly compact. Generative
AI contributed substantially to the construction and the proof.
The fixed point theorem and the normal structure result have been
formally verified in Lean~4 using Mathlib for the same admissible
choice of the sequence of tests. The formalization is available at
\doi{10.5281/zenodo.25582039}.
\end{abstract}
\maketitle

\section{Introduction}
The affine isometry
\[
 (x_1,x_2,\ldots)\longmapsto (1,x_1,x_2,\ldots)
\]
takes the closed unit ball of the usual \(c_0\) into itself. It also
preserves the positive part of the ball, as observed by Llorens-Fuster
and Sims \cite[p.~413]{LS}. Its fixed point equation prescribes the value one in every coordinate. The obstruction disappears in the closed unit ball of \(\ell_\infty\), where the constant sequence of ones is available. This elementary example illustrates the main difficulty with a compactification argument for \(c_0\). Even when a map extends isometrically and the extension has a fixed point, all its fixed points may lie outside the original space.

A Banach space \(X\) has the \emph{fixed point property} (FPP) if, whenever \(C\subset X\) is nonempty, bounded, closed and convex, every nonexpansive map \(T:C\to C\) has a fixed point. Here nonexpansiveness means that \(\|Tx-Ty\|\le\|x-y\|\) for all \(x,y\in C\). The \emph{weak FPP} restricts the domains to weakly compact convex sets. The \emph{affine FPP} retains all the domains in the original definition and restricts the maps to those preserving convex combinations. Throughout the paper the scalar field is real.

P.~K.~Lin \cite{Lin} constructed an equivalent norm on \(\ell_1\) with the FPP. His theorem showed that the FPP is compatible with nonreflexivity and raised the prospect of a similar result for \(c_0\). The following question has motivated a number of investigations into equivalent norms on \(c_0\), including \cite{ACM,BJ,Barroso}.
\begin{problem}
Is there an equivalent norm on \(c_0\) with the fixed point property?
\end{problem}

The distinction between the weak FPP and the FPP is particularly
sharp here. Maurey \cite[p.~VIII.18]{Maurey} proved that every
nonempty weakly compact convex subset of \(c_0\) with its usual norm
has the FPP. Llorens-Fuster and Sims \cite[Proposition~1]{LS} proved
that every bounded closed convex subset of this space with nonempty
interior fails the FPP. They conjectured that weak compactness is
necessary for a nonempty bounded closed convex set to have the FPP.
Building on their earlier work \cite{DLT03}, Dowling, Lennard and
Turett \cite{DLT04} proved this conjecture.

In \cite{Weak} we prove the weak FPP for every real Banach space
isomorphic to a subspace of \(c_0\). Equivalent norms preserve weak
compactness. The problem is therefore to find a single norm that
also works on \emph{all} nonempty bounded closed convex sets that
fail to be weakly compact. The proof below treats both kinds of
domains together and is independent of \cite{Weak}.

Many obstructions already occur for affine maps. Hern\'andez Linares \cite[\S4.2, p.~64, remark~2]{HL} specifically asked whether \(c_0\) admits an equivalent norm with the affine FPP. To describe one obstruction, call a sequence \((u_j)\) a \(c_0\)-sequence if \(Je_j=u_j\) defines an isomorphism of \(c_0\) onto the closed linear span of \((u_j)\). Property \(N_1\) of \'Alvaro, Cembranos and Mendoza \cite[Theorem~2 and Remark~3]{ACM} requires a \(c_0\)-sequence for which the diagonal operator
\[
 Du_j=\lambda_j u_j,\qquad 0\le\lambda_j<1,\qquad \lambda_j\to1,
\]
is contractive, that is, has norm at most one. In fact \(\|D\|=1\),
since \(\|Du_j\|/\|u_j\|=\lambda_j\to1\). On the image under \(J\) of the closed coefficient cube \(\{a\in c_0:0\le a_j\le1\}\), the map
\[
 Ja\longmapsto J\big((1-\lambda_j+\lambda_j a_j)_{j\ge1}\big)
\]
is well defined since \(1-\lambda_j\to0\) and \(0\le1-\lambda_j+\lambda_j a_j\le1\). It acts on differences by \(D\). Its fixed point equation would require \(a_j=1\) for every \(j\). Thus \(N_1\) rules out even the affine FPP. In particular, a premonotone \(c_0\)-sequence is an obstruction \cite[Corollary~3.6]{Barroso}. Indeed, if each projection \(Q_m\) deleting the first \(m\) terms of this sequence is contractive, then \(\sum_{m\ge1}2^{-m}Q_m\) is contractive and has diagonal entries \(1-2^{1-j}\) at \(u_j\).

A second obstruction is a contractive right shift \(Su_j=u_{j+1}\) on the closed linear span of a \(c_0\)-sequence. The partial sums of \((u_j)\) are bounded and \(x\mapsto u_1+Sx\) takes each partial sum to the next. This affine map leaves their closed convex hull invariant and has no fixed point there, again by uniqueness of coefficients.

The failure of the FPP can persist on every infinite-dimensional subspace, as in the renorming studied by Gamboa de Buen and N\'u\~nez-Medina \cite[Theorem~2]{GN}. Even the absence of asymptotically isometric copies of \(c_0\) does not suffice. Barrera-Cuevas and Jap\'on \cite[Theorem~3.1]{BJ} proved that equivalent norms that exclude such copies and fail the FPP are dense among the equivalent norms on \(c_0\).

With the assistance of generative AI, we answer the question affirmatively.

\begin{theorem}\label{main}
For every \(\eta>0\) there is a norm \(N\) on \(c_0\) such that
\begin{equation}\label{near}
 \sn x\le N(x)\le (1+\eta)\sn x\qquad(x\in c_0)
\end{equation}
and \((c_0,N)\) has the fixed point property.
\end{theorem}

To see the effect of the change of norm, keep the set
\(B=\{x\in c_0:\sn x\le1\}\) fixed. The opening example shows that
\(B\) fails the FPP for the supremum norm. Since \(B\) remains
bounded, closed and convex for \(N\), Theorem~\ref{main} gives a
fixed point for every \(N\)-nonexpansive self-map of this same set.
This holds for arbitrarily small \(\eta>0\).

The essential assertion is the existence of a renorming with the FPP. Indeed, the quantitative conclusion then follows abstractly from James's nondistortion theorem \cite{James}. If \(X\) is a renorming of \(c_0\) with the FPP, choose an isomorphism \(J:(c_0,\sn{\cdot})\to Y\) onto a closed subspace \(Y\subset X\) with \(\|J\|\|J^{-1}\|\le1+\eta\). The FPP passes to closed subspaces, since each admissible domain in such a subspace is also admissible in the ambient space. Thus \(x\mapsto\|J^{-1}\|\|Jx\|_X\) has the FPP and satisfies \eqref{near}. Our construction gives \eqref{near} directly on the original coordinates and provides additional information about the maps.

The formula \eqref{N} defines a norm with normal structure on \(\ell_\infty\)
(Proposition~\ref{normal}). The argument applies even to bounded
convex sets of positive diameter that are neither closed nor
coordinatewise compact. On \((c_0,N)\), every nonidentity nonexpansive self-map of a nonempty bounded closed convex set has an extension to the coordinatewise closure with precisely the same fixed points (Corollary~\ref{dichotomy}). It follows that every convex subset of its fixed point set is relatively weakly compact (Corollary~\ref{fixedconvex}). In particular, a nonexpansive map fixing a convex set that is not relatively weakly compact must be the identity on its entire domain.

\subsection*{Outline of the proof}
We use two norms \(L\) and \(N\) on \(\ell_\infty\). The first assigns rapidly decreasing weights to repeated occurrences of a dense family in the unit ball of \(\ell_1\). The second uses a countable norming family for \(L\). Its crucial feature is the following equivalence for bounded sequences \(v_n\) converging coordinatewise to \(v\) with \(\sn{v_n}\to A\).
\[
 N(v_n)\longrightarrow A
 \quad\Longleftrightarrow\quad L(v)\le A/2 .
\]
In Section~\ref{sec:normal} we combine this equivalence with the strict inequality \(L(x)>\sn x\) for \(x\ne0\) to prove that \((\ell_\infty,N)\) has normal structure. Coordinatewise lower semicontinuity of \(N\) then allows us to apply the minimal invariant set argument of Kirk~\cite{Kirk} to obtain a fixed point for every \(N\)-nonexpansive self-map of a nonempty bounded coordinatewise compact convex set.

For a bounded closed convex set \(C\subset c_0\), let \(K\) be its coordinatewise closure in \(\ell_\infty\). Section~\ref{sec:extension} constructs a nonexpansive extension \(F:K\to K\) of \(T:C\to C\). Two difficulties arise. Truncations can leave \(C\), and \(T\) need not be coordinatewise continuous. We approximate averages of truncations by actual points of \(C\) and prove an identity for the resulting extension by selecting finitely many cuts at prescribed quantiles.

The remaining task is to bring a fixed point back to \(C\). If \(Fz=z\notin c_0\), the size \(r=\limsup_i|z_i|\) of its tail is positive. In Sections~\ref{sec:tail} and~\ref{sec:comparison} we compare two pairs of points obtained by varying that tail. The second comparison forces equality in the limiting norm estimate above. This gives an estimate in \(L\) for the first pair. One coordinate that moves out along the tail detects the size of the difference of the images. The fixed coordinates identify its coordinatewise limit. In Section~\ref{sec:proof} we subdivide line segments to recover inequalities for individual functionals. Tests on pairs of coordinates force the image of each chord in the region under consideration to be parallel to that chord. The resulting rigidity shows that an exterior fixed point forces the extension to fix an initial portion of every segment joining that point to \(C\). Iterating along a single segment gives the entire segment, including its endpoint in \(C\).

\section{Preliminaries and the two norms}\label{sec:norms}
Write \(\sn x=\sup_i|x_i|\) for \(x\in\ell_\infty\), and let \(c_0\) consist of the sequences tending to zero. Denote the coordinate functionals by \(e_i^*\), the projection onto the first \(m\) coordinates by \(P_m\), and \(I-P_m\) by \(Q_m\). We write \(g(x)=\sum_i g_i x_i\) for the pairing of \(g\in\ell_1\) with \(x\in\ell_\infty\). On a bounded set this pairing is continuous in the topology of coordinatewise convergence for each fixed \(g\). Indeed, truncating \(g\) gives an error at most \(\sn x\sum_{i>m}|g_i|\).

\subsection{Coordinatewise closure}
Suppose \(C\) is a nonempty bounded closed convex subset of \(c_0\). Set
\[
 R=\sup_{x\in C}\sn x,\qquad K=\overline C^{\,\mathrm{coord}}\subset[-R,R]^{\NN}.
\]
The product of the compact intervals is compact and metrizable, and \(K\) is a compact convex subset of this product. We shall use
\begin{equation}\label{intersection}
 K\cap c_0=C.
\end{equation}
Indeed, for \(x\in K\cap c_0\) take \(x_n\in C\) converging coordinatewise to \(x\). Every continuous linear functional on \(c_0\) is represented by an element of \(\ell_1\). To see this, test the functional on finite sums of unit vectors with signs matching its values on them, and then use density of the finite sequences. The truncation estimate above gives weak convergence of \(x_n\) to \(x\). The Hahn--Banach separation theorem implies that \(C\) is weakly closed. This proves \eqref{intersection} and remains valid for any equivalent norm.

For \(z\in\ell_\infty\) put
\begin{equation}\label{radius}
 r(z)=\lim_{m\to\infty}\sn{Q_m z}=\limsup_i|z_i|=\dist_\infty(z,c_0).
\end{equation}
Using \(P_m z\in c_0\) gives \(\dist_\infty(z,c_0)\le\sn{Q_m z}\) for every \(m\). Conversely, for \(d\in c_0\) the inequality \(\big|\sn{Q_m(z-d)}-\sn{Q_mz}\big|\le\sn{Q_md}\to0\) gives \(r(z)=r(z-d)\le\sn{z-d}\). In particular \(r\) is \(1\)-Lipschitz for the supremum norm.

\subsection{A sequence of functionals}
Let $B_{\ell_1}=\{ f\in\ell_1\colon \| f\|_1\leq 1\}$ and put
\[
\mathcal G=\bigcup_{m\ge 1}\left\{ (q_1, q_2, \dots, q_m, 0,0,\dots)\colon \, q_i\in\mathbb{Q},\; \sum_i |q_i|\leq 1\right\}.
\]
This is a countable and norm dense set in \(\ball\). Given \(g\in\ball\) and \(\delta>0\), first choose \(m\) with \(\sum_{i>m}|g_i|<\delta/2\). Approximate each of the first \(m\) moduli from below by a nonnegative rational with error less than \(\delta/(2m)\), and restore the signs. The resulting vector belongs to \(\mathcal G\) and is within \(\delta\) of \(g\). List the members of \(\mathcal G\) as \(f_1,f_2,\ldots\), allowing repetitions. We shall use a sequence \((g_k)\) in \(\mathcal G\) in which each member occurs arbitrarily far out. For example, set
\begin{equation}\label{repeat}
 g_{2^{i-1}(2j-1)}=f_i\qquad(i,j\ge1).
\end{equation}
Every positive integer has a unique factorization \(k=2^{i-1}(2j-1)\) with \(i,j\ge1\). For fixed \(i\) these indices are unbounded as \(j\) varies. The only requirement on the order of the tests is
\[
 \forall f\in\mathcal G\quad\forall n\ge1\quad\exists k\ge n
 \quad g_k=f .
\]
The order can affect the particular norm obtained.

\subsection{The construction}
For \(k\ge1\) put \(d_k=2^{-k^2}\) and define
\begin{equation}\label{L}
 L(x)=\sup_{k\ge1}\big\{(1-d_k^2)\sn x+d_k|g_k(x)|\big\}
 \qquad(x\in\ell_\infty).
\end{equation}
Enumerate, with repetitions allowed, the functionals
\[
  (1-d_k^2)e_i^*+d_k\tau g_k,
  \qquad i,k\in\NN,\quad \tau\in\{-1,1\},
\]
as \((h_j)_{j\ge1}\). They have finite support and \(\|h_j\|_1\le2\). Since \(\max_{\tau=\pm1}|a+\tau b|=|a|+|b|\) for real \(a,b\), taking the supremum first over \(i\) and then over \(k\) gives
\begin{equation}\label{norming}
 L(x)=\sup_j |h_j(x)|.
\end{equation}

Fix \(\eta>0\), set \(b_j=2^{-j}\min\{1/50,\eta\}\), and put
\begin{equation}\label{N}
 p_j(x)=(1-b_j/2)\sn x+b_j|h_j(x)|,\qquad N(x)=\sup_j p_j(x).
\end{equation}
Each expression inside the suprema in \eqref{L} and \eqref{N} is the sum of a positive multiple of the supremum norm and a seminorm. The coefficients of \(\sn x\) tend to one, while the other terms are nonnegative. The bounds \(\|g_k\|_1\le1\) and \(\|h_j\|_1\le2\) therefore give
\begin{equation}\label{bounds}
 \sn x\le L(x)\le2\sn x,\qquad
 \sn x\le N(x)\le M\sn x,
\end{equation}
where
\[
 M=1+2b_1\le\min\{1.02,1+\eta\}.
\]
Thus both suprema are finite and define equivalent norms. Both are lower semicontinuous for coordinatewise convergence, since the supremum norm is lower semicontinuous and each functional used in the formulas has finite support. Every translated closed ball of either norm is therefore coordinatewise closed. We work with the explicit formulas on \(\ell_\infty\) throughout.

\subsection{Limits of the two norms}

For \(A\geq0\) and \(v\in\ell_\infty\), put
\[
 H_A(v)=\sup_{k\geq1}d_k\big(|g_k(v)|-d_k A\big).
\]
Since the terms in the supremum tend to zero, we have
\(H_A(v)\geq0\). Moreover, for every \(\lambda>0\),
\begin{equation}\label{scale}
 H_A(\lambda v)=\lambda H_{A/\lambda}(v).
\end{equation}

As we shall see in Lemma~\ref{profile}, \(H_A(v)\)
measures the excess of the limiting \(L\)-norm over
the limiting supremum norm \(A\). By varying \(A\),
we shall later isolate the contribution of individual
functionals \(g_k\).

\begin{lemma}\label{profile}
Let \((v_n)\) be a bounded sequence in \(\ell_\infty\)
converging coordinatewise to \(v\), and suppose that
\(\sn{v_n}\to A\). Then
\begin{align}
 \lim_n N(v_n)
 &=A+\sup_j b_j\big(|h_j(v)|-A/2\big),
 \label{outer}\\
 \lim_n L(v_n)
 &=A+H_A(v).
 \label{inner}
\end{align}
In particular,
\begin{equation}\label{flat}
 \lim_n N(v_n)=A
 \quad\Longleftrightarrow\quad L(v)\leq A/2.
\end{equation}
\end{lemma}

\begin{proof}
We first establish \eqref{outer}. For each \(j\geq1\),
we have
\begin{align*}
 \left|p_j(v_n)
 -\left((1-b_j/2)A+b_j|h_j(v)|\right)\right|&\leq
 (1-b_j/2)\left|\sn{v_n}-A\right|
 +b_j\big||h_j(v_n)|-|h_j(v)|\big|\\[1mm]
 &\leq
 \left|\sn{v_n}-A\right|
 +b_j|h_j(v_n-v)|.
\end{align*}
The first term tends to zero independently of \(j\).
To deal with the second term, observe that, for \(j>J\),
\[
 b_j|h_j(v_n-v)|
 \leq 2b_{J+1}\sup_m\sn{v_m-v}.
\]
Since \(b_j\to0\) and \((v_n)\) is bounded, the right-hand side can be made arbitrarily small by choosing \(J\) sufficiently large. On the other hand, for each fixed \(J\), the finite support of \(h_1,\ldots,h_J\) and the coordinatewise convergence of \((v_n)\) give
\[
 \max_{1\leq j\leq J}
 b_j|h_j(v_n-v)|\longrightarrow0.
\]
It follows that
\[
 \sup_{j\geq1}
 \left|p_j(v_n)
 -\left((1-b_j/2)A+b_j|h_j(v)|\right)\right|
 \longrightarrow0.
\]
Consequently,
\begin{align*}
 \lim_n N(v_n)
 &=\sup_j\left\{(1-b_j/2)A+b_j|h_j(v)|\right\}=A+\sup_j b_j\big(|h_j(v)|-A/2\big),
\end{align*}
which proves \eqref{outer}. The same argument applies to \(L\). Indeed, for every
\(k\geq1\),
\begin{align*}
 &\left|(1-d_k^2)\sn{v_n}+d_k|g_k(v_n)|
 -\left((1-d_k^2)A+d_k|g_k(v)|\right)\right|\\
 &\qquad\leq
 \left|\sn{v_n}-A\right|
 +d_k|g_k(v_n-v)|.
\end{align*}
Using \(d_k\to0\), the finite support of each \(g_k\)
and the estimate \(\|g_k\|_1\leq1\), we obtain
uniform convergence in \(k\). Hence
\begin{align*}
 \lim_n L(v_n)
 &=\sup_k\left\{(1-d_k^2)A+d_k|g_k(v)|\right\}\\
 &=A+\sup_k d_k\big(|g_k(v)|-d_kA\big)=A+H_A(v).
\end{align*}
This establishes \eqref{inner}. Finally, since
\[
 b_j\big(|h_j(v)|-A/2\big)\longrightarrow0,
\]
the supremum on the right-hand side of \eqref{outer}
after subtraction of \(A\) is nonnegative. It vanishes
precisely when
\[
 |h_j(v)|\leq A/2\qquad(j\geq1),
\]
because \(b_j>0\) for every \(j\). By \eqref{norming},
this is equivalent to \(L(v)\leq A/2\), proving
\eqref{flat}.
\end{proof}

\subsection*{A first use of both limit formulas}
Consider the linear part \(S(x_1,x_2,\ldots)=(0,x_1,x_2,\ldots)\) of the isometry in the introduction. We illustrate the order in which the two norms detect an increase in distance. In fact \(N(Sy)>N(y)\) for some \(y\) supported on just three coordinates.

Choose \(k\ge2\) with \(g_k=e_2^*\) and set \(t=(d_{k-1}d_k)^{-1/2}\). By recurrence we can take \(k\) so large that \(d_{k-1}t>1\) and \(d_kt+d_{k+1}/d_k<1\), since \(d_{k+1}/d_k\to0\). In \(H_t(e_1)\) the terms before \(k\) are negative, the \(k\)th term is \(-d_k^2t\), and all later terms are at most \(d_{k+1}\). Thus
\[
 H_t(e_1)\le d_{k+1}<d_k(1-d_kt)\le H_t(e_2).
\]
For \(x_n=e_1+te_n\), \(n>2\), the supremum norms of \(x_n,Sx_n\) are \(t\), while their coordinatewise limits are \(e_1,e_2\). By \eqref{inner}, we may fix \(n\) with \(L(Sx_n)>L(x_n)\). Put \(x=x_n\), \(A=2L(x)\) and \(y_m=x+Ae_m\) for \(m>n+1\). Now \(y_m,Sy_m\) both have supremum norm \(A\). Since \(L(x)=A/2<L(Sx)\), \eqref{outer} and \eqref{flat} give
\[
 \lim_m N(y_m)=A<\lim_m N(Sy_m).
\]
Taking \(m\) sufficiently large proves the claim. For a general nonexpansive map we use the two formulas in reverse order. Starting with an inequality for \(N\), we recover an estimate for \(L\) and then an estimate for each \(g_k\).

\section{Normal structure of the renormed space
\texorpdfstring{\(\ell_\infty\)}{l-infinity}}\label{sec:normal}

A Banach space \(X\) has \emph{normal structure} if every nonempty
bounded convex subset \(A\) of \(X\) with positive diameter contains
a point \(v\) such that
\[
 \sup_{x\in A}\|x-v\|<\diam A.
\]
A point \(v\in A\) is \emph{diametral} if equality holds.

We shall use \eqref{flat} twice, first on differences involving
convex combinations and then on differences of terms of a single
sequence. The final step uses the strict inequality
\[
 L(x)>\sn x\qquad(x\in\ell_\infty\setminus\{0\}).
\]
Indeed, given \(x\ne0\), choose \(s\geq1\) with \(x_s\ne0\).
Since \(e_s^*\in\mathcal G\) and each member of \(\mathcal G\)
occurs arbitrarily far out in \((g_k)\), we may choose \(k\) with
\(g_k=e_s^*\) and \(d_k\sn x<|x_s|\). It follows from \eqref{L} that
\[
 L(x)\geq (1-d_k^2)\sn x+d_k|x_s|
 =\sn x+d_k\big(|x_s|-d_k\sn x\big)>\sn x.
\]

\begin{proposition}\label{normal}
The Banach space \((\ell_\infty,N)\) has normal structure.
In particular, so does \((c_0,N)\).
\end{proposition}

\begin{proof}
Let \(A\subset\ell_\infty\) be nonempty, bounded and convex, with
\[
 \Delta=\diam_N A=\sup_{x,y\in A}N(x-y)>0.
\]
Suppose, towards a contradiction, that every point of \(A\) is
diametral.

\smallskip
\noindent\emph{Step 1. Construction of a sequence.}
Choose \(x_1\in A\) arbitrarily. Suppose that \(x_1,\ldots,x_{n-1}\)
have already been chosen, where \(n\geq2\). Consider the finite set
\[
 F_n=\left\{\tfrac78 x_j+\tfrac18 x_k:1\leq j,k<n\right\}
 \subset A.
\]
We include every pair of earlier indices so that the construction
will apply to any subsequence chosen later. Put
\[
 m_n=|F_n|,\qquad a_n=\frac1{m_n}\sum_{v\in F_n}v.
\]
By convexity, \(a_n\in A\). Since \(a_n\) is diametral,
we may choose \(x_n\in A\) such that
\[
 N(x_n-a_n)>\Delta-\frac1{nm_n}.
\]
For each \(v\in F_n\), convexity of the norm gives
\begin{align*}
 0\leq\Delta-N(x_n-v)
 &\leq\sum_{u\in F_n}\big(\Delta-N(x_n-u)\big)\\
 &=m_n\Delta-\sum_{u\in F_n}N(x_n-u)\\
 &\leq m_n\big(\Delta-N(x_n-a_n)\big)<\frac1n.
\end{align*}
Proceeding inductively, we obtain a sequence \((x_n)\) in \(A\)
satisfying
\begin{equation}\label{deficit}
 N\left(x_n-\tfrac78 x_j-\tfrac18 x_k\right)
 >\Delta-\frac1n\qquad(1\leq j,k<n).
\end{equation}

\smallskip
\noindent\emph{Step 2. Passage to a coordinatewise convergent subsequence.}
Since \((x_n)\) is bounded in \(\ell_\infty\), a diagonal argument
yields a subsequence \(u_n=x_{r_n}\) converging coordinatewise to
some \(w\in\ell_\infty\).

The point \(w\) need not belong to \(A\). We therefore form the
convex combinations in \eqref{deficit} using terms of the subsequence.
Fix \(k\geq1\), put \(y=u_k\) and, for \(n>k\), set
\[
 v_n=\tfrac78u_{n-1}+\tfrac18 y\in A.
\]
Since \(r_{n-1},r_k<r_n\), \eqref{deficit} gives
\[
 \Delta-\frac1{r_n}<N(u_n-v_n)\leq\Delta.
\]
Consequently \(N(u_n-v_n)\to\Delta\), while coordinatewise
\[
 u_n-v_n=u_n-\tfrac78u_{n-1}-\tfrac18 y
 \longrightarrow\tfrac18(w-y).
\]

\smallskip
\noindent\emph{Step 3. Recovering the supremum norm.}
Put \(B=\liminf_n\sn{u_n-v_n}\). By \eqref{bounds},
\[
 B\geq\frac{\Delta}{M}>\frac{\Delta}{2},
\]
since \(M<2\). Coordinatewise lower semicontinuity of the
supremum norm gives
\[
 \sn{w-y}\leq\liminf_n\sn{u_n-y}\leq\Delta.
\]
Using \eqref{bounds} once more, we obtain
\[
 L\left(\tfrac18(w-y)\right)
 =\tfrac18 L(w-y)\leq\tfrac14\sn{w-y}
 \leq\frac{\Delta}{4}<\frac B2.
\]
Choose a subsequence along which \(\sn{u_n-v_n}\to B\).
By \eqref{flat}, the corresponding \(N\)-norms converge to \(B\).
Since they also converge to \(\Delta\), we have \(B=\Delta\).
The upper bound \(\sn{u_n-v_n}\leq\Delta\) now gives
\[
 \lim_n\sn{u_n-v_n}=\Delta.
\]

\smallskip
\noindent\emph{Step 4. A second application of the limit formula.}
By the triangle inequality,
\begin{align*}
 \sn{u_n-v_n}
 &=\sn{\tfrac78(u_n-u_{n-1})+\tfrac18(u_n-y)}\\
 &\leq\tfrac78\sn{u_n-u_{n-1}}+\tfrac18\sn{u_n-y}\\
 &\leq\tfrac78\Delta+\tfrac18\sn{u_n-y}\leq\Delta.
\end{align*}
As the left-hand side tends to \(\Delta\), we conclude that
\(\sn{u_n-y}\to\Delta\). Furthermore,
\[
 \sn{u_n-y}\leq N(u_n-y)\leq\Delta,
\]
so \(N(u_n-y)\to\Delta\) as well. Since \(u_n-y\) converges
coordinatewise to \(w-y\), a second application of \eqref{flat}
yields \(L(w-y)\leq\Delta/2\). Recalling that \(y=u_k\) and that
\(k\) was arbitrary, we have proved
\begin{equation}\label{normalest}
 \lim_n\sn{u_n-u_k}=\Delta,\qquad
 L(w-u_k)\leq\frac{\Delta}{2}\qquad(k\geq1).
\end{equation}

\smallskip
\noindent\emph{Step 5. The contradiction.}
The strict inequality established at the beginning of this section
and \eqref{normalest} give
\[
 \sn{w-u_k}<\frac{\Delta}{2}\qquad(k\geq1).
\]
Indeed, this follows from \(\sn{w-u_k}<L(w-u_k)\) when \(w\ne u_k\)
and is immediate when \(w=u_k\). Fix \(k\geq1\). For every \(n\),
\[
 \sn{u_n-u_k}\leq\sn{u_n-w}+\sn{w-u_k}
 \leq\frac{\Delta}{2}+\sn{w-u_k}<\Delta.
\]
The upper bound \(\Delta/2+\sn{w-u_k}\) is independent of \(n\).
Passing to the limit in \(n\) and using \eqref{normalest}, we obtain
\[
 \Delta\leq\frac{\Delta}{2}+\sn{w-u_k}<\Delta,
\]
a contradiction. This proves normal structure of \((\ell_\infty,N)\).
The assertion for \((c_0,N)\) follows by restriction.
\end{proof}

We now combine Proposition~\ref{normal} with the minimal invariant
set argument of Kirk~\cite{Kirk}. Coordinatewise lower
semicontinuity of \(N\) allows us to work with coordinatewise compact
sets even when the mapping itself fails to be coordinatewise continuous.

\begin{corollary}\label{compact}
Every \(N\)-nonexpansive self-map of a nonempty bounded
coordinatewise compact convex subset \(K\) of \(\ell_\infty\)
has a fixed point.
\end{corollary}

\begin{proof}
Let \(F:K\to K\) be \(N\)-nonexpansive. Order the nonempty
coordinatewise closed convex subsets \(A\) of \(K\) satisfying
\(F(A)\subset A\) by reverse inclusion. This family contains \(K\).
Each nonempty chain has an upper bound given by its intersection,
which is nonempty by compactness. Zorn's lemma gives a minimal
invariant set \(A\) under inclusion.

Suppose that \(\Delta=\diam_N A>0\). By Proposition~\ref{normal},
there exists \(v\in A\) such that
\[
 d:=\sup_{x\in A}N(x-v)<\Delta.
\]
Consider the set
\[
 G=\{u\in A:N(u-x)\leq d\text{ for every }x\in A\}.
\]
Each translated closed \(N\)-ball is convex and coordinatewise
closed, so the same holds for \(G\). Moreover, \(v\in G\), and
\(G=A\) would imply \(\Delta\leq d\).

We claim that \(F(G)\subset G\). Fix \(u\in G\) and let
\[
 B=\{y\in\ell_\infty:N(y-Fu)\leq d\}.
\]
For every \(x\in A\), nonexpansiveness gives
\(N(Fx-Fu)\leq N(x-u)\leq d\). Hence \(F(A)\subset B\).
Since \(A\) is invariant, we obtain
\[
 F(A\cap B)\subset F(A)\subset A\cap B.
\]
The set \(A\cap B\) is nonempty, since it contains \(F(A)\),
and is convex and coordinatewise closed. Minimality gives
\(A\cap B=A\), so \(N(Fu-x)\leq d\) for every \(x\in A\).
This proves that \(Fu\in G\).

Thus \(G\) is a nonempty proper coordinatewise closed convex
invariant subset of \(A\), contradicting minimality. We conclude
that \(\diam_N A=0\). Hence \(A\) is a singleton, whose unique
element is fixed by \(F\).
\end{proof}

\section{Extending a map by averages of truncations}\label{sec:extension}
In this section, we develop the extension procedure outlined in the introduction. We state the hypotheses on the norm explicitly. Fix \(C,K,R\) as in Section~\ref{sec:norms}.  Suppose \(\mathcal{N}\) is a coordinatewise lower semicontinuous norm on \(\ell_\infty\) satisfying
\begin{equation}\label{regular}
 \sn u\le\mathcal{N}(u)\le M\sn u,\qquad
 \limsup_{m\to\infty}\mathcal{N}(P_m u)\le\mathcal{N}(u)
 \quad(u\in\ell_\infty)
\end{equation}
for some \(M<\infty\). Fix an \(\mathcal{N}\)-nonexpansive map \(T:C\to C\). The norm \(N\) satisfies \eqref{regular} by \eqref{bounds} and \eqref{outer}, since \(P_m u\to u\) coordinatewise and \(\sn{P_m u}\to\sn u\).

The main difficulty in constructing the extension is that,
for \(x\in K\), the truncations \(P_i x\) need not approach
\(C\) in the supremum norm. Our strategy for overcoming this difficulty is to consider
averages of truncations with widely separated indices and
to show that these averages can be approximated in the
supremum norm by elements of \(C\)
(Lemma~\ref{approx}). The order in which the indices tend
to infinity will also play a crucial role in establishing
a composition identity for the resulting extension
(Lemma~\ref{composition}).

\subsection*{Ultrafilter limits}
In this and the following sections we shall take several limits in a prescribed order. For this purpose,
we introduce some notation and recall a few elementary facts about ultrafilter limits. Let \(\mathcal V\) be an ultrafilter on an arbitrary index set \(I\). For a bounded family of real numbers \((s_i)_{i\in I}\), we write
\[
 \lim_{i\to\mathcal V}s_i=s
\]
if
\[
 \{i\in I:|s_i-s|<\delta\}\in\mathcal V
 \qquad(\delta>0).
\]
Existence and uniqueness follow from compactness and
the Hausdorff property of a closed interval containing
the family. Such limits preserve finite sums, products
and inequalities.

For a uniformly bounded family
\((v_i)_{i\in I}\) in \(\ell_\infty\), we write
\[
 v=\clim_{i\to\mathcal V}v_i
\]
whenever
\[
 v(k)=\lim_{i\to\mathcal V}v_i(k)
 \qquad(k\geq1).
\]
This is precisely convergence along \(\mathcal V\)
in the topology of coordinatewise convergence, since
a basic neighborhood imposes conditions on only
finitely many coordinates and an ultrafilter is closed
under finite intersections.

All the conclusions of Lemma~\ref{profile} remain
valid when ordinary limits are replaced by limits
along an ultrafilter on an arbitrary index set.
Indeed, once the uniform tail estimates have been
established, the proof requires only finitely many
coordinate conditions, which can be imposed
simultaneously along the ultrafilter.

In particular, if \(v=\clim_{i\to\mathcal V}v_i\) for a uniformly
bounded family and \(\mathcal N\) satisfies the hypotheses of this
section, then
\[
 \mathcal N(v)\leq\lim_{i\to\mathcal V}\mathcal N(v_i).
\]
Indeed, for each \(\delta>0\) the set
\(\{u:\mathcal N(u)>\mathcal N(v)-\delta\}\) is a coordinatewise
open neighborhood of \(v\). Hence the ultralimit on the right is
at least \(\mathcal N(v)-\delta\) for every \(\delta>0\).

\subsection{Order of the limits}
Fix a free ultrafilter \(\U\) on \(\NN=\{1,2,\ldots\}\). We use the coordinatewise limit convention introduced above.
For an increasing tuple \(i_1<\cdots<i_l\), define
\[
 a=\frac1l\sum_{\nu=1}^l P_{i_\nu}.
\]
By a slight abuse of notation, we also use \(a\) to denote the tuple or the corresponding sequence of
multiplier coefficients, as the context dictates. The coefficient at \(i\) equals \(l^{-1}\#\{\nu:i_\nu\ge i\}\). It is one through the first cut \(i_1\) and zero beyond the last cut \(i_l\). Products of multipliers are coordinatewise products and \(1-a\) means \(I-a\). Hence
\[
(ax)_i=a(i)x_i,\qquad a(i):=\frac{\# \{\nu\colon i_\nu\ge i\}}{l}\qquad (i\in\mathbb{N}).
\]
For a bounded scalar function \(\varphi\) of the tuple, our convention is
\begin{equation}\label{order}
 \lim_a\varphi(a)=
 \lim_{l\to\U}\lim_{i_1\to\U}\cdots\lim_{i_l\to\U}
 \varphi\left(\frac1l\sum_{\nu=1}^lP_{i_\nu}\right).
\end{equation}
The rightmost limit is taken first. For fixed earlier indices we may require a later index to exceed any bound depending on them, since every cofinite set belongs to \(\U\). We may therefore assign arbitrary bounded values on tuples that fail to be strictly increasing. Applying \eqref{order} to indicator functions defines an ultrafilter on the disjoint union of the tuple spaces. Indeed each indicator has limit zero or one, and products and complements are preserved. The phrase \emph{for almost every \(a\)} refers to this ultrafilter.

We use \(b\) for a second tuple, with length \(m\) and cuts \(j_1<\cdots<j_m\). In \(\lim_a\lim_b\) the limit over the entire second tuple is taken with \(a\) fixed. In particular \(j_1>i_l\) for almost every \(b\), so \(ba=a\). We use the same free ultrafilter at every index, including each length. This convention does not license an interchange of limits. For example, the iterated limits of \(\mathbf 1_{\{j>i\}}\) in the two orders are \(1\) and \(0\).

Combining this convention with our notation for
coordinatewise ultralimits, we write
\(v=\clim_a v_a\) for a bounded family \((v_a)\)
in \(\ell_\infty\) whenever
\[
 v(k)=\lim_a v_a(k)
 =\lim_{l\to\U}\lim_{i_1\to\U}\cdots\lim_{i_l\to\U}
 v_a(k)
 \qquad (k\in\NN).
\]
Thus, each coordinate is kept fixed throughout the
iterated ultralimits.

\begin{lemma}\label{approx}
For each \(x\in K\) there are \(c_a(x)\in C\) with
\begin{equation}\label{approximation}
 \lim_a\sn{c_a(x)-ax}=0 .
\end{equation}
The same choices can be made so that, for each fixed \(l\), the iterated limit of this error over the \(l\) cuts is at most \(R/l\).
\end{lemma}

\begin{proof}
Fix \(x\in K\). Since \(K\) is the coordinatewise closure
of \(C\), for each \(i\in\NN\) we may choose
\(x^{(i)}\in C\) such that
\[
 \sn{P_i(x^{(i)}-x)}\le\frac1i.
\]
Moreover, since \(x^{(i)}\in c_0\), there exists an
integer \(m(i)>i\) such that
\[
 \sn{Q_{m(i)}x^{(i)}}\le\frac1i.
\]
Both \(x^{(i)}\) and \(m(i)\) may depend on \(x\). We suppress this dependence in the notation and keep
these choices fixed throughout the proof. For each \(i\in\NN\), put \(E_i=x^{(i)}-P_i x\). We first observe that the error \(E_i\) is uniformly small outside the finite interval \((i,m(i)]\). Indeed, it suffices to note that
\[
 |E_i(k)|\le
 \begin{cases}
  1/i, & k\le i,\\[2mm]
  R,   & i<k\le m(i),\\[2mm]
  1/i, & k>m(i).
 \end{cases}
\]
Here the middle estimate follows from \(\sn{x^{(i)}}\le R\), since \(x^{(i)}\in C\), whereas the other two follow from the choices of \(x^{(i)}\) and \(m(i)\), respectively.

Now fix \(l\in\NN\). For each increasing tuple
\(i_1<\cdots<i_l\), let
\[
c_a(x)=\frac1l\sum_{\nu=1}^l x^{(i_\nu)}.
\]
By the convexity of \(C\), we have \(c_a(x)\in C\).
Our aim is to ensure that at any given coordinate at
most one of the errors \(E_{i_\nu}\) requires the
bound \(R\). To this end, we claim that, for almost every tuple of
length \(l\),
\[
 i_{\nu+1}>m(i_\nu)
 \qquad(1\le\nu<l).
\]
Indeed, once \(i_\nu\) is fixed, the set
\[
 A_{i_\nu}
 =\{i\in\NN\colon i>m(i_\nu)\}
\]
is cofinite and hence belongs to \(\U\).
Thus, when taking the ultralimit with respect to
\(i_{\nu+1}\), we may restrict \(i_{\nu+1}\) to
\(A_{i_\nu}\). More explicitly, in the innermost limit in
\eqref{order}, the indices \(i_1,\ldots,i_{l-1}\)
are fixed, so we may require \(i_l>m(i_{l-1})\).
Proceeding successively from right to left in the
iterated ultralimits, we obtain all the above
inequalities simultaneously for almost every tuple
of length \(l\). Therefore, for each such tuple, the intervals
\[
 I_\nu=(i_\nu,m(i_\nu)],
 \qquad 1\le\nu\le l,
\]
are pairwise disjoint. In particular, for every
\(k\in\NN\),
\[
 \sum_{\nu=1}^l\mathbf{1}_{I_\nu}(k)\le1.
\]
On the other hand, the preceding estimates give
\[
 |E_{i_\nu}(k)|
 \le R\mathbf{1}_{I_\nu}(k)+\frac1{i_\nu}.
\]
Since
\[
 c_a(x)-ax
 =\frac1l\sum_{\nu=1}^l
   (x^{(i_\nu)}-P_{i_\nu}x)
 =\frac1l\sum_{\nu=1}^l E_{i_\nu},
\]
we obtain, for every \(k\in\NN\),
\begin{align*}
 |(c_a(x)-ax)(k)|
 &\le \frac1l\sum_{\nu=1}^l|E_{i_\nu}(k)|\\
 &\le \frac Rl
       \sum_{\nu=1}^l\mathbf{1}_{I_\nu}(k)
       +\frac1l\sum_{\nu=1}^l\frac1{i_\nu}\le \frac Rl+\frac1{i_1},
\end{align*}
where the last inequality follows from
\(i_1\le i_\nu\) for every \(\nu\). Taking the supremum over \(k\), we conclude that
\[
 \sn{c_a(x)-ax}\le\frac Rl+\frac1{i_1}
\]
for almost every tuple of length \(l\).
Therefore, keeping \(l\) fixed and taking the
iterated ultralimits over the cuts, we obtain
\[
 0\le
 \lim_{i_1\to\U}\cdots\lim_{i_l\to\U}
 \sn{c_a(x)-ax}
 \le\frac Rl,
\]
since \(\lim_{i_1\to\U}1/i_1=0\).
This proves the second assertion.

Finally, taking the ultralimit as \(l\to\U\), we get
\[
 0\le\lim_a\sn{c_a(x)-ax}
 \le\lim_{l\to\U}\frac Rl=0,
\]
which proves \eqref{approximation}.
\end{proof}

\begin{proposition}\label{extend}
The formula
\begin{equation}\label{extension}
 F(x)=\clim_a T(c_a(x))\qquad(x\in K)
\end{equation}
defines an \(\mathcal{N}\)-nonexpansive extension \(F:K\to K\) of \(T\). The extension is independent of the choices in Lemma~\ref{approx} for the fixed ultrafilter.
\end{proposition}
\begin{proof}
Every coordinate of \(T(c_a(x))\) lies in \([-R,R]\). The coordinatewise limit lies in \(K\) since \(K\) is coordinatewise closed. Two families satisfying \eqref{approximation} differ by a vector tending to zero in supremum norm and hence in \(\mathcal N\). The same holds for their images under \(T\). If \(x\in C\), then \(\sn{x-ax}\le\sn{Q_{i_1}x}\to0\). Hence \(c_a(x)\to x\) in norm and \(F(x)=T(x)\).

For \(h=x-y\), \(x,y\in K\), fix a coordinate \(k\). For every length \(l\), the cofinite condition \(i_1\ge k\) implies \(a(k)=1\). Thus \((ah)_k=h_k\) for almost every \(a\), and \(\clim_a ah=h\). Given \(\delta>0\), \eqref{regular} gives \(\mathcal{N}(P_i h)\le\mathcal{N}(h)+\delta\) for all sufficiently large \(i\). For almost every \(a\) this holds at every cut of \(a\), so convexity gives \(\mathcal{N}(ah)\le\mathcal{N}(h)+\delta\). The reverse limiting inequality follows from lower semicontinuity. Hence \(\lim_a\mathcal{N}(ah)=\mathcal{N}(h)\). Thus
\begin{align*}
 \mathcal{N}(Fx-Fy)&\le\lim_a \mathcal{N}\big(T(c_a(x))-T(c_a(y))\big)\\
 &\le\lim_a \mathcal{N}(c_a(x)-c_a(y))\\
 &=\lim_a \mathcal{N}(ah)=\mathcal{N}(h).
\end{align*}
The first inequality follows from coordinatewise lower semicontinuity, and the first equality follows from \eqref{approximation} and \eqref{regular}.
\end{proof}

\subsection{A composition identity}
We now fix the points \(x^{(i)}\) in the proof of Lemma~\ref{approx} once for each \(x\in K\), and use their averages for every tuple. Write
\[
 F_q(x)=\clim_{k_1\to\U}\cdots\clim_{k_q\to\U}
 T\left(\frac1q\sum_{\nu=1}^q x^{(k_\nu)}\right).
\]
Thus \(F(x)=\clim_{q\to\U}F_q(x)\). Proposition~\ref{extend} allows this choice without changing \(F\). The bound \(R/q\) at each fixed length will be used below. Convergence in \eqref{approximation} alone would give no bound at an individual length.

The following identity describes how \(F\) behaves when the coordinates beyond the cuts are multiplied by a fixed scalar. We make no assumption of coordinatewise continuity on \(F\).

\begin{lemma}\label{composition}
Let \(x\in K\) and \(c\in[0,1]\) be fixed. Suppose \(V_a\in K\) and
\[
 \delta_a=\sn{V_a-(a+c(1-a))x}\longrightarrow0
\]
in the limit \eqref{order}. Then \(\clim_a F(V_a)=F(x)\).
\end{lemma}
\begin{proof}
We include both endpoints \(c=0,1\) in a single estimate. The case \(c=1\) will give a uniform bound for \(F_q-F\). By definition,
\begin{equation}\label{double}
 \clim_a F(V_a)=\clim_a\clim_b T(c_b(V_a)).
\end{equation}
For fixed \(a\) and almost every \(b\), \(ba=a\). Since \(\sn{bu}\le\sn u\) for every \(u\), this gives
\[
 \sn{bV_a-((1-c)a+cb)x}\le\delta_a.
\]

\smallskip\noindent\emph{Selection of cuts.}
Fix \(q\ge1\) and take \(l,m>2q\), with all cuts of \(b\) later than those of \(a\). The multiplier \((1-c)a+cb\) assigns mass \((1-c)/l\) to each of the first \(l\) cuts and \(c/m\) to each of the last \(m\) cuts. For \(\nu=1,\ldots,q\), mark the first cut at which the cumulative mass reaches or exceeds \(\xi_\nu=(\nu-1/2)/q\). Since each mass is less than \(1/(2q)\), the marked cuts are distinct. Write \(A_q\) for their tuple and also for their equally weighted average of projections. For pairs of tuples outside these conditions, set \(A_q=(1,\ldots,q)\). This convention does not affect \(\lim_a\lim_b\), since for each fixed first tuple the first cut of the second tuple eventually exceeds the last cut of the first, and both lengths tend to infinity in their respective limits.

Under these conditions, at coordinate \(i\), the original coefficient is \(1-s\), where \(s\) is the mass of all cuts strictly before \(i\). The new coefficient is \(1-q^{-1}\#\{\nu:\xi_\nu\le s\}\). These numbers differ by at most \(1/q\), since the \(\xi_\nu\) are the midpoints of the \(q\) equal subintervals of \([0,1]\). Therefore
\[
 \sn{((1-c)a+cb)x-A_qx}\le\sn x/q.
\]
We compare two points of \(C\) by the estimate
\begin{align}
 \sn{c_b(V_a)-c_{A_q}(x)}
 &\le \sn{c_b(V_a)-bV_a}+\delta_a\notag\\
 &\quad+\sn x/q+\sn{A_qx-c_{A_q}(x)}.\label{fourerrors}
\end{align}

\smallskip\noindent\emph{The order of the selected limits.}
For any bounded scalar function \(\psi\) of an increasing \(q\)-tuple we claim that
\begin{equation}\label{law}
 \lim_a\lim_b \psi(A_q)=
 \lim_{k_1\to\U}\cdots\lim_{k_q\to\U}\psi(k_1,\ldots,k_q).
\end{equation}
The first \(p=\#\{\nu:\xi_\nu\le1-c\}\) marks select positions
\(\lceil l\xi_\nu/(1-c)\rceil\) in the first tuple. The remaining marks select positions \(\lceil m(\xi_\nu-1+c)/c\rceil\) in the second. A formula is used only for a nonempty group of marks, so its denominator is positive. For \(c=1\) all marks fall in the second tuple, and for \(c=0\) all fall in the first. A mark equal to \(1-c\) selects the last cut of the first tuple. In particular \(p\) is independent of both lengths, and the positions in the first tuple are independent of \(m\).

Fix \(l>2q\) and the first tuple. For each \(m>2q\), take the limits over the \(m\) cuts of the second tuple. An unused variable can be deleted from an iterated limit because the limit of a constant is that constant. Here one can first disregard the ordering constraints, which hold on a set of full ultrafilter measure, and extend \(\psi\) arbitrarily to unordered selected tuples. Deleting the unused variables leaves precisely \(q-p\) successive limits with the first \(p\) selected cuts fixed. The result is independent of \(m>2q\), so the limit in \(m\) preserves it. Deleting the unused variables of the first tuple then leaves the first \(p\) limits. The result is the right side of \eqref{law} for every \(l>2q\), and hence also after taking the limit in \(l\). This argument includes \(p=0\) and \(p=q\).

\smallskip\noindent\emph{Passage to the limit.}
Apply \eqref{law} first to each coordinate of \(T(c_{(k_1,\ldots,k_q)}(x))\) and then to the scalar approximation error at the same tuple. Both functions depend only on the selected indices, as the points \(x^{(i)}\) have already been fixed. We obtain
\[
 \clim_a\clim_b T(c_{A_q}(x))=F_q(x),\qquad
 \lim_a\lim_b\sn{A_qx-c_{A_q}(x)}\le R/q ,
\]
where the second assertion also uses Lemma~\ref{approx}. In \eqref{fourerrors} the first term tends to zero in \(b\) for every fixed \(a\), and \(\delta_a\) tends to zero in \(a\). Since \(\sn{Tu-Tv}\le M\sn{u-v}\) for \(u,v\in C\), each coordinate of \eqref{double} differs from the corresponding coordinate of \(F_q(x)\) by at most \(2MR/q\). This bound is uniform in the coordinate, so
\[
 \sn{\clim_a F(V_a)-F_q(x)}
 \le \frac{M(\sn x+R)}{q}\le\frac{2MR}{q}.
\]
For \(c=1\) and \(V_a=x\), the left side is \(\sn{F(x)-F_q(x)}\). Comparing the two bounds through \(F_q(x)\) gives
\[
 \sn{\clim_a F(V_a)-F(x)}\le 4MR/q
\]
for every \(q\ge1\). Letting \(q\to\infty\) proves the identity.
\end{proof}

\begin{corollary}\label{uniform}
For the averages just defined,
\[
 \sup_{x\in K}\sn{F_q(x)-F(x)}\le 2MR/q\qquad(q\ge1).
\]
In particular the outer limit in the length can be taken as an ordinary uniform limit.
\end{corollary}
\begin{proof}
Take \(c=1\) and \(V_a=x\) in the comparison with \(F_q(x)\) in the proof of Lemma~\ref{composition}. Then \(\delta_a=0\) and the bound \(2MR/q\) is independent of \(x\). The limits in the cuts still use \(\U\).
\end{proof}

\section{Moving a fixed point toward the original domain}\label{sec:tail}

We isolate a geometric observation about a closed set of fixed points. It will let us work on short segments even when the original domain has large diameter. For any map \(F\) write \(\Fix F=\{z:Fz=z\}\).

\begin{proposition}\label{descent}
Let \(Y\) be a normed space, \(E\subset Y\) a closed linear subspace, \(K\subset Y\) convex and \(C=K\cap E\ne\varnothing\). Let \(F:K\to K\) have relatively closed fixed point set. Suppose there are \(\alpha>0\) and \(0<\ep<1\) with the following property. For every \(z\in\Fix F\setminus E\), \(d\in C\) and \(0<\lambda\le\ep\),
\begin{equation}\label{segmentcondition}
 \lambda\|d-z\|\le\alpha\dist(z,E)
 \quad\Longrightarrow\quad (1-\lambda)z+\lambda d\in\Fix F .
\end{equation}
If \(F\) has a fixed point outside \(E\), then \(F\) fixes every point of \(C\).
\end{proposition}
\begin{proof}
Fix such a \(z\) and any \(d\in C\). Choose
\[
 \lambda=\min\{\ep,\alpha\dist(z,E)/\|d-z\|\}>0,\qquad
 z_n=d+(1-\lambda)^n(z-d)\quad(n\ge0).
\]
By convexity \(z_n\in K\). Since \(d\in E\) and \(E\) is linear,
\[
 \dist(z_n,E)=(1-\lambda)^n\dist(z,E)>0,\qquad
 \|z_n-d\|=(1-\lambda)^n\|z-d\|.
\]
Thus the hypothesis of \eqref{segmentcondition} persists with the same \(d,\lambda\). Starting at \(z_0=z\), induction gives \(z_{n+1}=(1-\lambda)z_n+\lambda d\in\Fix F\). The same implication holds at \(z_n\) for every \(0<\lambda'\le\lambda\), so the whole segment \([z_n,z_{n+1}]\) is fixed pointwise. As \(z_n\to d\in K\), relative closedness gives \(Fd=d\).
\end{proof}

We now take \(\mathcal{N}=N\) in Section~\ref{sec:extension}. Keep \(C,K,T,F\) fixed as there. Corollary~\ref{compact} gives \(\Fix F\ne\varnothing\). We shall apply Proposition~\ref{descent} to \(Y=(\ell_\infty,\sn{\cdot})\) and \(E=c_0\), using \eqref{intersection}. Its closedness hypothesis holds because \(F\) is Lipschitz in the supremum norm by \eqref{bounds}. We first record a formula for the size of a modified tail.

\begin{lemma}\label{mix}
For \(p,z\in\ell_\infty\), \(\lambda\in\RR\), and \(r=r(z)\), we have
\begin{align*}
 \clim_a\big(ap+\lambda(1-a)z\big)&=p,\\
 \lim_a\sn{ap+\lambda(1-a)z}&=\max\{\sn p,|\lambda|r\}.
\end{align*}
\end{lemma}
\begin{proof}
The vector agrees with \(p\) through \(i_1\) and with \(\lambda z\) beyond \(i_l\). We obtain coordinatewise convergence and the lower bound \(\max\{\sn{P_{i_1}p},|\lambda|\sn{Q_{i_l}z}\}\) for its norm. Beyond \(i_1\), each entry is a convex combination of the corresponding entries of \(p\) and \(\lambda z\). Thus the norm is at most \(\max\{\sn p,|\lambda|\sn{Q_{i_1}z}\}\). Both bounds have the asserted limit.
\end{proof}

\begin{corollary}\label{distance}
For every \(z\in K\), writing \(z_a=c_a(z)\), we have
\[
 \clim_a z_a=z,\qquad
 \lim_a N(z-z_a)=\lim_a\sn{z-z_a}=r(z)=\dist_\infty(z,C).
\]
\end{corollary}
\begin{proof}
By Lemma~\ref{approx}, \(z-z_a=(1-a)z+o(1)\) in supremum norm. Lemma~\ref{mix} with \(p=0\) and \(\lambda=1\) gives the coordinatewise and supremum norm limits. The coordinatewise limit of \(z-z_a\) is zero, so \eqref{flat} gives the same limit for \(N\). Since \(z_a\in C\subset c_0\), \eqref{radius} yields
\[
 r(z)\le\dist_\infty(z,C)\le\lim_a\sn{z-z_a}=r(z).
\]
\end{proof}

\subsection{The local assertion}
Fix \(z\in\Fix F\setminus C\). By \eqref{intersection}, \(z\notin c_0\). Write
\[
 r=r(z)>0,\qquad z_a=c_a(z),\qquad
 \alpha=1/256,\qquad \ep=\alpha/2=1/512 .
\]
Define
\begin{align}
 C_z&=\{d\in C:\sn{d-z}\le2r\},\notag\\
 W&=\{\rho z+(1-\rho)d:d\in C,\ 1-\ep\le\rho\le1,\ (1-\rho)\sn{d-z}\le\alpha r\}.\label{W}
\end{align}
Corollary~\ref{distance} gives \(z_a\in C_z\) for almost every \(a\). The set \(W\) is the intersection of the closed supremum ball about \(z\) of radius \(\alpha r\) with the convex hull of \(\{z\}\) and \((1-\ep)z+\ep C\). Thus \(W\) is convex and lies in \(K\). In particular,
\begin{equation}\label{Wh}
 \sn{v-z}\le2\ep r=\alpha r,\qquad
 \sn{v-w}\le2\alpha r\qquad(v,w\in W).
\end{equation}
For each \(d\in C\) we can take a positive step \(\lambda\le\ep\) toward \(d\) with \(\lambda\sn{d-z}\le\alpha r\). The point \(x=(1-\lambda)z+\lambda d\) then lies in \(W\). For \(e\in C_z\), even the full step \(\ep\) is allowed because \(2\ep=\alpha\). Thus \(y=(1-\lambda)z+\lambda e\) also lies in \(W\). We shall use the two segments \([z,x]\) and \([x,y]\). The first determines the direction of \(Fx-z\). Taking \(e=z_a\) on the second segment will allow us to use the limit \(N(z-z_a)\to r\). Proving \(W\subset\Fix F\) will establish \eqref{segmentcondition} by \eqref{radius}.

\subsection{Admissible changes of the tail}
We shall use points \(x=\rho z+(1-\rho)d\) with \(d\in C\) and \(0<\rho\le1\), allowing \(d\) outside \(C_z\). The coefficient \(\rho\) is determined by \(x\), since two different coefficients would imply \(z\in c_0\). When \(\rho=1\) the choice of \(d\) has no effect. For \(0<t\le\rho\) put
\begin{equation}\label{D}
 D_a(x,t)=tz+(\rho-t)z_a+(1-\rho)d .
\end{equation}
The coefficients are nonnegative and sum to one, so \(D_a(x,t)\in K\). For \(t<1\) it has the representation
\begin{equation}\label{secondrep}
 D_a(x,t)=tz+(1-t)d_a,\qquad
 d_a=\frac{(\rho-t)z_a+(1-\rho)d}{1-t}\in C .
\end{equation}
This is why the operation may be performed a second time.

\begin{lemma}\label{change}
For fixed \(x,t\) as above,
\begin{align}
 D_a(x,t)&=ax+t(1-a)z+o(1),\label{Da}\\
 \clim_a F(D_a(x,t))&=F(x).\label{DF}
\end{align}
Here and below a vector error \(o(1)\) tends to zero in supremum norm along the indicated ultrafilter.
\end{lemma}
\begin{proof}
The difference in \eqref{Da} equals
\[
 (\rho-t)(z_a-az)+(1-\rho)(1-a)d .
\]
The first term tends to zero by Lemma~\ref{approx}. For the second, \(\sn{(1-a)d}\le\sn{Q_{i_1}d}\to0\) because \(d\in c_0\). Furthermore,
\[
 ax+t(1-a)z-\big(a+(t/\rho)(1-a)\big)x
 =-\frac{t(1-\rho)}{\rho}(1-a)d .
\]
This tends to zero as well. Apply Lemma~\ref{composition} with \(c=t/\rho\in[0,1]\) and \(V_a=D_a(x,t)\).
\end{proof}

\subsection{A coordinate common to several comparisons}
For each \(a\) choose an index \(j_a>i_l\) such that
\begin{equation}\label{moving}
 \big||z_{j_a}|-r\big|<1/i_l,\qquad |T(z_a)_{j_a}|<1/i_l.
\end{equation}
The first condition holds at arbitrarily large indices by \eqref{radius}. The second holds eventually for fixed \(a\) because \(T(z_a)\in c_0\). We make this choice once, independently of \(x,t\).

\begin{lemma}\label{pin}
Let \(x=\rho z+(1-\rho)d\) as in \eqref{D}, \(0<t\le\rho\), \(t<1\). If
\begin{equation}\label{small}
 L(x-z)\le \tfrac12\min\{t,1-t\}r ,
\end{equation}
then
\[
 \lim_a\big|F(D_a(x,t))_{j_a}-tz_{j_a}\big|=0 .
\]
\end{lemma}
\begin{proof}
Set \(p=x-z\) and \(y_a=D_a(x,t)\). Lemma~\ref{change} and \eqref{approximation} give
\begin{align*}
 y_a-z_a &=ap+t(1-a)z+o(1),\\
 y_a-z   &=ap-(1-t)(1-a)z+o(1).
\end{align*}
Both differences converge coordinatewise to \(p\). Since \(\sn p\le L(p)\), Lemma~\ref{mix} and \eqref{small} give supremum norm limits \(tr\) and \((1-t)r\), respectively. Condition \eqref{small} is exactly what is needed to apply \eqref{flat} to both families. We obtain
\[
 \lim_a N(y_a-z_a)=tr,\qquad \lim_a N(y_a-z)=(1-t)r.
\]
Write \(\xi_a=F(y_a)_{j_a}\). Since \(F(z_a)=T(z_a)\) and \(Fz=z\), we have
\begin{align*}
 |\xi_a|&\le |T(z_a)_{j_a}|+N(y_a-z_a)\le tr+o(1),\\
 |\xi_a-z_{j_a}|&\le N(y_a-z)\le(1-t)r+o(1).
\end{align*}
For almost every \(a\), \(z_{j_a}\ne0\). Multiplication by its sign yields
\[
 |z_{j_a}|-(1-t)r-o(1)
 \le \operatorname{sgn}(z_{j_a})\xi_a\le tr+o(1).
\]
Both bounds tend to \(tr\), as does \(t|z_{j_a}|\). This proves the claim.
\end{proof}

\section{Two comparisons of tails}\label{sec:comparison}
For \(v,w\in W\) we will compare \(y_a=D_a(v,t)\) and \(y'_a=D_a(w,t')\) at two distinct levels \(t,t'\). To estimate the distance between their images in \(L\), we first prove a local estimate for a pair \(x,y\) by introducing a second tuple \(b\). We then apply that estimate to \(x=y_a\), \(y=y'_a\) with \(a\) fixed. The two comparisons use different information about the images. Lemma~\ref{pin} controls one moving coordinate, and Lemma~\ref{change} identifies the limits at all fixed coordinates.

\begin{lemma}\label{transfer}
Let \(P,Q\) be norms on \(\ell_\infty\) equivalent to the supremum norm with \(P\ge\sn{\cdot}\). Suppose that for bounded families \(u_i\to u\) coordinatewise along a given ultrafilter, with \(\sn{u_i}\to A\), one has
\[
 P(u_i)\to A\quad\Longleftrightarrow\quad Q(u)\le\kappa A
\]
for a fixed \(\kappa>0\). Let \(G:E\to\ell_\infty\), \(E\subset\ell_\infty\), be \(P\)-nonexpansive. Suppose \(x,y,x_i,y_i\in E\) and the following limits hold along that ultrafilter.
\begin{align*}
 x_i-y_i&\longrightarrow x-y &&\text{coordinatewise},\\
 Gx_i-Gy_i&\longrightarrow Gx-Gy &&\text{coordinatewise},\\
 \sn{x_i-y_i}&\longrightarrow A=Q(x-y)/\kappa .
\end{align*}
Assume the input differences are bounded and that there are real numbers \(s_i\) such that \(s_i\to A\) and \(s_i\le\sn{Gx_i-Gy_i}\). Then \(Q(Gx-Gy)\le Q(x-y)\).
\end{lemma}
\begin{proof}
Since \(Q(x-y)=\kappa A\), the implication from right to left gives \(P(x_i-y_i)\to A\). The output differences are bounded by nonexpansiveness and equivalence of the norms. In
\[
 s_i\le\sn{Gx_i-Gy_i}\le P(Gx_i-Gy_i)\le P(x_i-y_i)
\]
both middle quantities tend to \(A\) by squeezing. Applying the implication from left to right to the output differences gives \(Q(Gx-Gy)\le\kappa A=Q(x-y)\).
\end{proof}

\begin{lemma}\label{localL}
Suppose \(x=\rho z+(1-\rho)d\), \(y=\rho' z+(1-\rho')e\), with \(d,e\in C\), \(5/8\le\rho,\rho'\le1\). If
\begin{equation}\label{regime}
 L(x-z),L(y-z)\le3r/16,\qquad L(x-y)\le r/16 ,
\end{equation}
then \(L(Fx-Fy)\le L(x-y)\).
\end{lemma}
\begin{proof}
Put
\[
 \gamma=2L(x-y)/r,\qquad s'=1/2,\qquad s=1/2+\gamma .
\]
We have \(0\le\gamma\le1/8\), so \(s\le5/8\le\rho\) and \(s'\le\rho'\). For a new tuple \(b\) take
\[
 X_b=D_b(x,s),\qquad Y_b=D_b(y,s').
\]
Since \(\min\{s,1-s,s',1-s'\}\ge3/8\), the first two bounds in \eqref{regime} permit the use of Lemma~\ref{pin} with the same \(j_b\) for both points. Subtraction gives
\begin{equation}\label{lower}
 \lim_b |(F(X_b)-F(Y_b))_{j_b}|=(s-s')r=\gamma r.
\end{equation}
By Lemma~\ref{change}, \(\clim_b(F(X_b)-F(Y_b))=Fx-Fy\), and
\[
 X_b-Y_b=b(x-y)+\gamma(1-b)z+o(1).
\]
This difference converges coordinatewise to \(x-y\). Its supremum norm tends by Lemma~\ref{mix} to
\[
 \max\{\sn{x-y},\gamma r\}=\gamma r=2L(x-y).
\]
Apply Lemma~\ref{transfer} with \(P=N\), \(Q=L\), \(\kappa=1/2\), \(G=F\) and \(E=K\). The required equivalence is \eqref{flat}. The scalar family in \eqref{lower} is bounded above by the supremum norm of the output difference and converges to the required value \(2L(x-y)\).
\end{proof}

\begin{proposition}\label{two}
Set \(u=1/64\) and \(A_0=ur\). For every \(v,w\in W\) and \(k\ge1\),
\begin{equation}\label{recovered}
 (1-d_k^2)A_0+d_k|g_k(Fv-Fw)|\le A_0+H_{A_0}(v-w).
\end{equation}
\end{proposition}
\begin{proof}
Let \(h=v-w\), \(t=31/32\), \(t'=t-u=61/64\), and form
\[
 y_a=D_a(v,t),\qquad y'_a=D_a(w,t').
\]
The coefficients of \(z\) in \eqref{W} are at least \(1-\ep>t>t'\), so the operation is defined. By \eqref{Wh} and \eqref{bounds},
\[
 L(v-z),L(w-z)\le2\alpha r=r/128
 \le\tfrac12\min\{t,1-t,t',1-t'\}r=r/64 .
\]
Lemmas~\ref{pin} and~\ref{change} imply
\begin{align}
 \lim_a |(F(y_a)-F(y'_a))_{j_a}|&=ur=A_0,\label{peak}\\
 \clim_a(F(y_a)-F(y'_a))&=Fv-Fw.\label{coord}
\end{align}
In \eqref{peak} the index \(j_a\) varies with \(a\). In \eqref{coord} we take the limit at each fixed coordinate. The latter assertion by itself gives no control at \(j_a\).

To apply Lemma~\ref{localL}, first note that \eqref{secondrep} gives representations of \(y_a,y'_a\) with coefficients \(t,t'\ge5/8\) of \(z\) and remaining points in \(C\). By \eqref{Da},
\[
 B_a=y_a-y'_a=ah+u(1-a)z+o(1).
\]
Since \(\sn h\le2\alpha r<ur\), Lemma~\ref{mix} yields
\begin{equation}\label{B}
 \clim_a B_a=h,\qquad \lim_a\sn{B_a}=ur.
\end{equation}
Likewise, \(y_a-z=a(v-z)-(1-t)(1-a)z+o(1)\), and the corresponding formula holds for \(y'_a-z\). As \(\alpha<1-t<1-t'\), it follows that
\[
 \lim_a\sn{y_a-z}=r/32,\qquad \lim_a\sn{y'_a-z}=3r/64.
\]
Thus for almost every \(a\),
\[
 \sn{B_a}\le2ur,\qquad \sn{y_a-z},\sn{y'_a-z}\le3r/32 .
\]
Using \(L\le2\sn{\cdot}\) gives \(L(B_a)\le4ur=r/16\) and the two remaining bounds of \eqref{regime}. Hence
\begin{equation}\label{inter}
 L(F(y_a)-F(y'_a))\le L(B_a)
\end{equation}
for almost every \(a\). Indeed, each of the three numerical upper bounds on the supremum norms strictly exceeds the corresponding limit, and we need only the intersection of these three sets of tuples.

In this application \(a\) is fixed throughout the proof of Lemma~\ref{localL}. In particular the point \(d_a\) in \eqref{secondrep} belongs to \(c_0\) and satisfies \(\sn{(1-b)d_a}\to0\) as \(b\) varies. No uniformity in \(a\) is required. The parameter \(s=1/2+2L(B_a)/r\) is also fixed in the limit over \(b\).

Finally, \eqref{B} and \eqref{inner} give \(\lim_a L(B_a)=A_0+H_{A_0}(h)\). Put \(U_a=F(y_a)-F(y'_a)\). For each fixed \(k\), \eqref{L} and \eqref{inter} give, for almost every \(a\),
\[
 (1-d_k^2)|(U_a)_{j_a}|+d_k|g_k(U_a)|\le L(B_a).
\]
Take the limit over \(a\) using \eqref{peak} for the first term and \eqref{coord} and finite support of \(g_k\) for the second. This proves \eqref{recovered} without having to identify the limit of \(\sn{U_a}\). In particular, the same \(A_0\) works for every pair on each segment in \(W\).
\end{proof}

\section{Rigidity and proof of the main theorem}\label{sec:proof}
We now show why a single positive value of \(A_0\) in \eqref{recovered} suffices. Subdivision of a segment changes the effective parameter in \(H_A\), allowing one functional at a time to be recovered. The argument requires an estimate only on the segment in question.

\begin{proposition}\label{rigidity}
Let \(v,w\in\ell_\infty\) and \(G:[w,v]\to\ell_\infty\). Suppose that for some \(A>0\), every \(x,y\in[w,v]\) and every \(k\ge1\) satisfy
\begin{equation}\label{onelevel}
 d_k|g_k(Gx-Gy)|\le d_k^2 A+H_A(x-y).
\end{equation}
Then there is a scalar \(\mu\in[-1,1]\) such that
\begin{equation}\label{dom}
 Gv-Gw=\mu(v-w).
\end{equation}
\end{proposition}
\begin{proof}
Put \(h=v-w\). For \(k\ge2\) choose the integer \(m_k=2^{k(k-1)}\) and put \(t_k=A m_k\). The point of this choice is the separation
\[
 d_{k-1}t_k=A\,2^{k-1}\longrightarrow\infty,\qquad
 d_k t_k=A\,2^{-k}\longrightarrow0,\qquad
 \frac{d_{k+1}}{d_k}=2^{-2k-1}\longrightarrow0 .
\]
For large \(k\) we have \(\sn h<d_{k-1}t_k\). Each term \(d_i(|g_i(h)|-d_i t_k)\) with \(i<k\) is then negative. The term with \(i=k\) is bounded above by \(d_k|g_k(h)|\), and those with \(i>k\) are bounded above by \(d_{k+1}\sn h\). It follows that
\begin{equation}\label{isolate}
 \frac{H_{t_k}(h)}{d_k}\le |g_k(h)|+\frac{d_{k+1}}{d_k}\sn h .
\end{equation}

Subdivide the segment from \(w\) to \(v\) into \(m_k\) equal parts. Its division points \(w_j=w+(j/m_k)h\) for \(0\le j\le m_k\) lie in \([w,v]\). For \(1\le j\le m_k\), \eqref{onelevel} and \eqref{scale} give
\begin{align*}
 |g_k(Gw_j-Gw_{j-1})|
 &\le d_k A+\frac{H_A(h/m_k)}{d_k}\\
 &=\frac1{m_k}\left(d_k t_k+\frac{H_{t_k}(h)}{d_k}\right).
\end{align*}
Summing over \(j\), using \(w_0=w\), \(w_{m_k}=v\) and applying \eqref{isolate}, we find
\begin{equation}\label{telescoping}
 |g_k(Gv-Gw)|\le |g_k(h)|+d_kt_k+\frac{d_{k+1}}{d_k}\sn h .
\end{equation}
Only the values of \(G\) at the division points have been used. No continuity of \(G\) is required.
For any fixed \(f\in\mathcal G\), take \(k\to\infty\) through the indices with \(g_k=f\). Both errors vanish. With \(u=Gv-Gw\) we have proved
\[
 |f(u)|\le |f(h)|\qquad(f\in\mathcal G).
\]
For \(i,j\ge1\) and \(s\in\mathbb Q\), apply this inequality to
\((e_j^*-s e_i^*)/(1+|s|)\). Cancelling the common denominator and using continuity in \(s\) gives
\[
 |u(j)-su(i)|\le|h(j)-s h(i)|\qquad(s\in\RR).
\]
In particular \(|u(i)|\le|h(i)|\) for every \(i\). If \(h=0\), take \(\mu=0\). Otherwise choose \(i\) with \(h(i)\ne0\). For each \(j\), setting \(s=h(j)/h(i)\) yields \(u(j)=(u(i)/h(i))h(j)\), as required, with \(\mu=u(i)/h(i)\in[-1,1]\).
\end{proof}

\begin{lemma}\label{localfix}
For every \(z\in\Fix F\setminus C\), the set \(W\) in \eqref{W} is contained in \(\Fix F\).
\end{lemma}
\begin{proof}
Fix \(x=(1-\lambda)z+\lambda d\in W\) with \(d\in C\) and \(0<\lambda\le\ep\). The remaining point \(z\) is fixed by hypothesis. Subtracting \((1-d_k^2)A_0\) in \eqref{recovered} gives \eqref{onelevel} on every segment in \(W\) with \(A=A_0>0\).

On the first segment \([z,x]\), Proposition~\ref{rigidity} and \(Fz=z\) yield
\[
 Fx-z=\mu(x-z),\qquad Fx=(1-\mu\lambda)z+\mu\lambda d
\]
for a fixed \(\mu\in[-1,1]\). To determine \(\mu\), recall that \(z_a=c_a(z)\in C_z\) for almost every \(a\). For each such \(a\), set
\[
 y_a=(1-\lambda)z+\lambda z_a\in W.
\]
Indeed, \(\lambda\sn{z_a-z}\le 2\ep r=\alpha r\). On the second segment \([x,y_a]\), the same proposition gives
\[
 Fy_a-Fx=\nu_a(y_a-x)=\nu_a\lambda(z_a-d)\in c_0.
\]
The scalar \(\nu_a\) may depend on \(a\). Since \(d\in c_0\) and \(Fz_a=Tz_a\in c_0\), the difference \(Fy_a-Fz_a\) agrees with \((1-\mu\lambda)z\) modulo \(c_0\). Using \(1-\mu\lambda>0\), \eqref{radius} and nonexpansiveness, we obtain
\begin{align*}
 (1-\mu\lambda)r
 &=r(Fy_a-Fz_a)\le\sn{Fy_a-Fz_a}\\
 &\le N(Fy_a-Fz_a)\le N(y_a-z_a)
 =(1-\lambda)N(z-z_a).
\end{align*}
Corollary~\ref{distance} gives \((1-\mu\lambda)r\le(1-\lambda)r\) in the limit. Since \(r,\lambda>0\), this forces \(\mu\ge1\). Therefore \(\mu=1\) and \(Fx=x\).
\end{proof}

\begin{corollary}\label{dichotomy}
For the extension in \eqref{extension}, if \(T\ne I_C\), then \(\Fix F=\Fix T\). If \(T=I_C\), then \(F=I_K\).
\end{corollary}
\begin{proof}
For each \(z\in\Fix F\setminus c_0\), Lemma~\ref{localfix} gives
\eqref{segmentcondition} with \(E=c_0\) and the supremum norm on
\(\ell_\infty\). Indeed, \(r(z)=\dist_\infty(z,c_0)\), and
\(\alpha=1/256\) and \(\ep=1/512\) are independent of \(z\).
Since \(F\) is Lipschitz in the supremum norm, \(\Fix F\) is relatively
closed in \(K\). If any such \(z\) exists, Proposition~\ref{descent}
therefore gives \(T=F|_C=I_C\).

Consequently, if \(T\ne I_C\), every fixed point of \(F\) belongs to
\(K\cap c_0=C\), and \(F|_C=T\) gives \(\Fix F=\Fix T\).
If \(T=I_C\), then \(F(x)=\clim_a c_a(x)=x\) for every \(x\in K\)
by Lemma~\ref{approx}.
\end{proof}

\begin{proof}[Proof of Theorem~\ref{main}]
The norm in \eqref{N} satisfies \eqref{near} by \eqref{bounds}. Let \(C\) be an arbitrary nonempty bounded closed convex subset of \(c_0\), and \(T:C\to C\) an \(N\)-nonexpansive map. If \(T=I_C\), every point of \(C\) is fixed. Otherwise Proposition~\ref{extend} gives the extension \(F:K\to K\). Corollary~\ref{compact} gives a fixed point of \(F\), which belongs to \(\Fix T\) by Corollary~\ref{dichotomy}.
\end{proof}

\section{Formal verification in Lean}\label{sec:formal}
Version \texttt{0.1.0} of \emph{FPPc0}~\cite{FPPc0} includes the Lean
sources, a dependency manifest, a reproducibility report and a verification
script. The sources are also available on GitHub at
\href{https://github.com/Cleon-SB/FPPc0}{\texttt{Cleon-SB/FPPc0}}.

The declaration \texttt{FPPc0.main\_theorem} in \texttt{MainTheorem.lean} proves Theorem~\ref{main} in Lean~4 with Mathlib (both at version \texttt{4.37.0-rc2}). The quantifiers place the choice of norm after \(\eta\) and before \(C\) and \(T\). The real space \(c_0\) is represented by continuous functions vanishing at infinity on the discrete natural numbers. The new norm is encoded as a seminorm, with definiteness following from the lower bound in \eqref{near}. The two bounds justify testing closedness and boundedness in the original norm. The map is an arbitrary self-map of the subtype \(C\) satisfying the distance inequality for the new norm.

\subsection*{Correspondence with the argument}
The formalization numbers coordinates and tests from zero. It enumerates finite lists of rational coefficients with coordinate indices, dividing each functional by the maximum of one and the sum of the absolute coefficients. Every element of \(\mathcal G\) has such a representation. Pairing natural numbers repeats each test at unbounded indices. The order may differ from \eqref{repeat}. Both formal results use
the same admissible enumeration. Since the conclusion of
Theorem~\ref{main} is existential, a single such choice suffices. The explicit maximum with the base value in the code for the two suprema is redundant here because the terms tend to that value.

A separate module, \texttt{SequentialNormalStructure.lean}, proves
Proposition~\ref{normal} for the formal construction. The declaration
\texttt{FPPc0.proposition\_3\_1} covers both \(\ell_\infty\) and \(c_0\).
It uses the suprema defining the diameter and the radius about a point.
The set is assumed nonempty, bounded and convex, with positive diameter.
The proof imposes the finite constraints in \eqref{deficit} by successive
midpoints. In Step~3 it shows that every subsequence of the supremum
norms has a further subsequence converging to \(\Delta\).

The formal proof of Theorem~\ref{main} uses only the
coordinatewise compact case of Proposition~\ref{normal}, proved
separately using a diametral net and an ultrafilter.

In Lemma~\ref{approx} the code uses the tolerance \(1/(i+1)\), allowing the unused cut \(i=0\). For the moving coordinate in \eqref{moving}, the formal proof
uses \(1/(n+1)\), where \(n\) is the outer length parameter.
For every fixed length, \(1/i_l\) tends to zero in the innermost
limit. The tolerance \(1/(n+1)\) tends to zero in the outer limit.
Both choices thus give zero in the iterated limit, which is all the
argument requires.

The two comparisons lead to \texttt{recovered}. The segment argument is implemented in \texttt{dominate\_segment}, \texttt{segment\_scalar} and \texttt{fix\_towards}. The declarations \texttt{null\_domain\_fpp} and \texttt{renorm\_fpp} then give the fixed point assertion first for null sequences inside \(\ell_\infty\) and finally for \(c_0\) itself.

\subsection*{Scope of verification}
The file \texttt{Audit.lean} checks a second statement of Theorem~\ref{main} with the predicates for equivalence and the FPP expanded. With Git and Elan installed, unpack the archive \cite{FPPc0} and run the following commands in the directory containing the \texttt{lean/} subdirectory.
\par\smallskip
\noindent\begin{minipage}{\linewidth}
\small
\begin{verbatim}
cd lean
lake exe cache get
lake build FPPc0.Audit
lake env lean FPPc0/Audit.lean
lake build FPPc0.SequentialNormalStructure
lake env lean FPPc0/SequentialNormalStructure.lean
lake build +FPPc0
\end{verbatim}
\end{minipage}\par\smallskip
\noindent The first two \texttt{lake build} commands cover the mathematical proofs. The
last command builds the root module and \texttt{FPPc0.Basic},
bringing the total to 39 modules. The two direct invocations of Lean
print the axiom dependencies. For both main declarations,
Lean reports precisely \texttt{propext}, \texttt{Classical.choice} and \texttt{Quot.sound} as axioms.

The formal fixed point proof establishes existence. The full
dichotomy in Corollary~\ref{dichotomy} and the additional conclusions
of Section~\ref{sec:remarks}, including the relative weak compactness
assertion, lie outside the scope of these formal statements.

\section{Concluding remarks}\label{sec:remarks}
\subsection*{Convex sets of fixed points}
The proof of Corollary~\ref{dichotomy} uses the composition identity in Lemma~\ref{composition} to bring fixed points back to \(C\). Mere existence of a nonexpansive extension does not supply this step. The freedom to choose the approximants in Proposition~\ref{extend} gives a consequence stated entirely in the original space.

\begin{corollary}\label{fixedconvex}
Let \(C\) be a nonempty bounded closed convex subset of \((c_0,N)\), and let \(T:C\to C\) be nonexpansive. If \(T\ne I_C\), every convex subset \(D\) of \(\Fix T\) is relatively weakly compact. In particular, every norm-closed convex subset of \(\Fix T\) is weakly compact.
\end{corollary}
\begin{proof}
We may suppose \(D\ne\varnothing\). Write \(K_D=\overline D^{\,\mathrm{coord}}\subset K\). Given \(z\in K_D\), choose \(z^{(i)}\in D\) with \(\sn{P_i(z^{(i)}-z)}\le1/i\). Their averages \(c_a(z)\) belong to \(D\) by convexity. They satisfy \eqref{approximation} by the disjoint interval estimate in Lemma~\ref{approx}. By the independence assertion of Proposition~\ref{extend}, these
approximants compute the same extension \(F\) for our fixed
ultrafilter. Since \(T\) fixes every point of \(D\), we obtain
\[
 F(z)=\clim_a T(c_a(z))=\clim_a c_a(z)=z .
\]
By Corollary~\ref{dichotomy}, \(K_D\subset\Fix T\subset c_0\). The set \(K_D\) is coordinatewise compact, being closed in the compact space \(K\). On bounded subsets of \(c_0\) the coordinatewise and weak topologies coincide. Indeed the coordinate functionals are weakly continuous, and each member of \(\ell_1\) is uniformly approximated there by its finite truncations. Thus \(K_D\) is weakly compact and contains \(D\). If \(D\) is norm closed, then \(D=K_D\cap c_0=K_D\) by \eqref{intersection} applied to \(D\).
\end{proof}

Convexity enters when we average the approximants. We make no assertion here that \(\Fix T\) itself is convex.

\subsection*{A consequence of segment rigidity}
Suppose \eqref{onelevel} holds for every pair in a convex set \(V\) containing three noncollinear points, with \(A>0\) fixed. Then \(Gv=v_0+\mu v\) on \(V\) for some \(v_0\in\ell_\infty\) and \(|\mu|\le1\). Indeed, fix \(z\in V\) and write \(Gv-Gz=\mu_v(v-z)\) for \(v\ne z\) by Proposition~\ref{rigidity}. If \(v-z,w-z\) are independent, subtracting these identities and applying the proposition on \([v,w]\) gives \(\mu_v=\mu_w\). For dependent nonzero directions, compare each with a point outside their common line through \(z\). Thus all \(\mu_v\) agree, and \(v_0=Gz-\mu z\). Lemma~\ref{localfix} needs only the two indicated segments and requires no dimension assumption.

\subsection*{Choice of weights}

In \eqref{N} one may take any positive \(b_j\to0\) with \(\sup_j b_j<1/2\), replacing the numerical bound \(M\le1.02\) in \eqref{bounds} by \(M=1+2\sup_j b_j<2\). Indeed the uniform estimate in Lemma~\ref{profile} then uses \(\sup_{j>J}b_j\), and the strict inequality \(M/2<1\) in Proposition~\ref{normal} is preserved. To retain \eqref{near} it suffices also to require \(2\sup_j b_j\le\eta\).

In \eqref{L} one may use any decreasing positive sequence with \(d_1<1\) and \(d_{k+1}/d_k\to0\). Rebuild the norming family \((h_j)\) using these weights. The bounds for \(L\) in \eqref{bounds} remain valid. In the proof of Proposition~\ref{rigidity}, for \(k\ge2\) set
\[
 m_k=\left\lceil\frac{1}{A\sqrt{d_{k-1}d_k}}\right\rceil,
 \qquad t_k=A m_k.
\]
Then \(d_{k-1}t_k\ge\sqrt{d_{k-1}/d_k}\to\infty\) and
\(d_k t_k\le\sqrt{d_k/d_{k-1}}+A d_k\to0\).
Monotonicity controls the terms on either side of \(k\) in \eqref{isolate}, and the ratio condition eliminates the last error in \eqref{telescoping}.

\subsection*{The original shift}
For the usual supremum norm the shift in the introduction extends by \eqref{extension} to the same coordinate formula on the full cube, since each output coordinate depends on at most one input coordinate. Its unique fixed point there is the constant sequence of ones. For the norm constructed here, Corollary~\ref{dichotomy} rules out an exterior fixed point of the extension \eqref{extension} of any nonidentity nonexpansive self-map of a nonempty bounded closed convex subset of \(c_0\).

\section*{Acknowledgments}
This work was completed during the author's visit to the Department of
Mathematics at Texas A\&M University from December~1 to December~15, 2026.
The author thanks Professor Florent Baudier for the invitation and for
the opportunity to present a talk on several open problems in Metric Fixed Point Theory at the Banach and Metric Space
Geometry Seminar.

\medskip

\section*{Declaration of generative AI and AI-assisted technologies in the manuscript preparation process}
The author used OpenAI's GPT-6.3 Astra in the mathematical investigation
and OpenAI Codex in the Lean formalization, reproducibility checks and
revision of the manuscript. The author set the research objectives,
formulated intermediate questions and conjectures, contributed
mathematical arguments and directed the investigation. The initial work
concerned equivalent norms on \(c_0\) that fail property \(N_1\) while
admitting contractive right shifts. This led the author to ask whether
both obstructions could be excluded simultaneously.

Generative AI contributed substantially to the design of candidate norms and the development of the proof. It also assisted in testing potential counterexamples, checking intermediate claims, drafting and revising the exposition, and writing Lean code. Several arguments were revised in the course of formalization. Section~\ref{sec:formal} describes the mathematical statement checked by Lean and the scope of that check. The author takes full responsibility for the mathematical content, originality and integrity of the manuscript.

\end{document}